\documentclass[11pt,a4paper]{article}
\usepackage[T1]{fontenc}
\usepackage{lmodern}
\usepackage[a4paper,hmargin=22mm,vmargin=21mm]{geometry}
\usepackage{mathtools,amssymb,amsthm}
\usepackage{microtype}
\usepackage{capt-of}
\usepackage{tikz}
\usetikzlibrary{calc,arrows.meta}
\definecolor{sea}{RGB}{0,93,99}
\definecolor{clay}{RGB}{165,66,33}
\definecolor{ink}{RGB}{28,47,63}
\definecolor{west}{RGB}{179,207,230}
\definecolor{east}{RGB}{248,212,154}
\definecolor{north}{RGB}{161,216,205}
\definecolor{farwest}{RGB}{222,143,125}
\definecolor{fareast}{RGB}{189,202,145}
\definecolor{south}{RGB}{180,163,203}
\usepackage[hidelinks,pdfencoding=auto]{hyperref}
\newcommand{\paperkeywords}{Borsuk's problem, diameter partitions, spherical coverings, constant width}
\hypersetup{
  pdftitle={The Optimal Diameter Bound for Partitioning Three-Dimensional Sets into Six Parts},
  pdfauthor={Alexander Tolmachev},
  pdfsubject={The exact value of d\unichar{8323},\unichar{8326} in the quantitative Borsuk problem},
  pdfkeywords={\paperkeywords}
}

\newtheorem{theorem}{Theorem}
\newtheorem{lemma}[theorem]{Lemma}
\newtheorem{corollary}[theorem]{Corollary}
\numberwithin{equation}{section}
\DeclareMathOperator{\diam}{diam}
\DeclareMathOperator{\conv}{conv}
\DeclareMathOperator{\dist}{dist}
\DeclareMathOperator{\SO}{SO}
\newcommand{\R}{\mathbb R}
\newcommand{\sphere}{\mathbb S^2}
\newcommand{\norm}[1]{\lVert #1\rVert}
\newcommand{\ip}[2]{\langle #1,#2\rangle}
\newcommand{\oct}{\mathcal O}
\newcommand{\lab}{\mathcal E}
\newcommand{\signs}{\mathcal S}
\newcommand{\eps}{\varepsilon}
\newcommand{\rad}{d_*}
\title{The Optimal Diameter Bound for Partitioning\\Three-Dimensional Sets into Six Parts}
\author{Alexander Tolmachev\footnote{Moscow Institute of Physics and Technology; email: tolmachev.ad@phystech.edu}}
\date{}

\begin{document}
\maketitle

\begin{abstract}
We prove that every set of diameter $D>0$ in $\R^3$ can be partitioned
into at most six parts, each of diameter at most $D\sqrt{2/3}$.
Together with Heppes's 1998 theorem for the sphere, this gives
$d_{3,6}=\sqrt{2/3}$. To our knowledge, this is the first exact
value of $d_{3,k}$ for arbitrary subsets of $\R^3$ in the
nontrivial range $k\ge4$.

We introduce a rule for cutting the edges of an enclosing regular
octahedron using twelve support values of the set.
Only the edges of two regular tetrahedra formed by the face centres
can realize the bound. By rotating the tetrahedra independently,
we show that every compact extremal set contains eight caps of a
fixed positive angular radius on one sphere, centred at the vertices
of an inscribed cube. For sets of at most $N$ points the optimal
factor is $\sqrt{2/3}-\Theta(N^{-1/2})$.

For both the sphere and the solid ball, the largest open cap whose
removal preserves the bound has angular radius
$\arccos(5/(3\sqrt3))\approx15.79^\circ$.


\end{abstract}

\section{Introduction}

For a nonempty bounded set $X\subset\R^3$ and an integer $k\ge1$, put
\[
 d_k(X)=\inf_{\substack{X=X_1\sqcup\cdots\sqcup X_m\\1\le m\le k}}
              \max_{1\le i\le m}\diam X_i,
 \qquad d_{3,k}=\sup_{\substack{X\subset\R^3\\\diam X=1}} d_k(X),
\]
where distances are Euclidean. A cover gives a partition with the same bound
by assigning each point to the first set covering it and discarding
empty parts. Taking closures gives $d_k(\overline X)=d_k(X)$.

A regular tetrahedron gives $d_{3,k}=1$ for $k\le3$.
The values $d_{3,4}$ and $d_{3,5}$ remain unknown.

In 2026 Voronov~\cite{V} disproved Gale's conjecture~\cite{Ga}
that the ball is extremal for four parts. His set of $101$ points gives
$d_{3,4}>0.88928$. Later that year Tolmachev~\cite{T} improved this
lower bound and the 2022 upper bound $d_{3,4}\le0.966$ of Tolmachev,
Protasov and Voronov~\cite{TPV}, obtaining $0.89053<d_{3,4}<0.9348$.
For five parts Tolmachev lowered the 2010 upper bound of Kupavskii and
Raigorodskii~\cite{KR} from $0.9425$ to $0.91023$.

\medskip
\noindent\begin{minipage}[c]{.65\linewidth}
Let $B$ be the closed ball of radius $1/2$ about $0$ and $\Sigma$ its
boundary. Projecting the faces of an inscribed cube radially onto
$\Sigma$ gives six regions. Figure~\ref{cubefig} shows them from opposite
sides. Each has diameter $\sqrt{2/3}$, the length of the face diagonal
$AB$. In 1998 Heppes~\cite{H} proved optimality on $\Sigma$. Since
$1/2<\sqrt{2/3}$, coning to the centre gives $d_6(B)=d_6(\Sigma)$.
\end{minipage}\hfill\begin{minipage}[c]{.33\linewidth}
\centering
\begin{tikzpicture}[font=\small,line cap=round,line join=round]
\pgfmathsetmacro{\corner}{sqrt(2/3)}
\pgfmathsetmacro{\incl}{acos(1/sqrt(3))}
\pgfmathsetmacro{\minor}{1/sqrt(2)}
\foreach \offset/\signx/\tone in {-1.305/1/north,1.305/-1/south}{
  \begin{scope}[shift={(\offset,0)},scale=1.05,xscale=\signx]
    \fill[\tone] (0,0) circle(1);
    \foreach \ang/\other in {-45/farwest,45/fareast,135/west,225/east}{
      \begin{scope}[rotate=\ang]
        \filldraw[fill=\other,draw=ink,semithick]
          (45:1) arc(45:135:1)--(135:\corner)
          arc(180-\incl:\incl:1 and \minor)--cycle;
      \end{scope}}
    \draw[ink,thick] (0,0) circle(1);
    \ifnum\signx=1
      \draw[ink!83,densely dotted]
        (-\corner,0)--(0,\corner)--(\corner,0)--(0,-\corner)--cycle;
      \draw[clay,line width=.9pt,dash pattern=on 2.4pt off 1.6pt]
        (-\corner,0)--(\corner,0);
      \foreach \side/\txt in {-1/A,1/B}{
        \fill[clay] ({\side*\corner},0) circle(1pt);
        \node[ink] at ({\side*.43},.17) {$\txt$};}
    \fi
  \end{scope}}
\end{tikzpicture}\par
\let\normalsize\footnotesize
\setlength{\abovecaptionskip}{2pt}

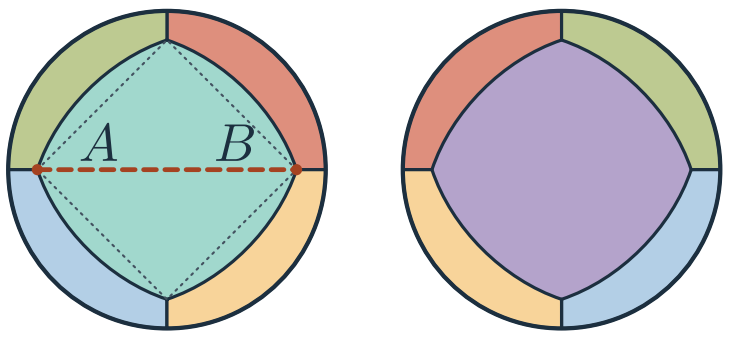
\captionof{figure}{The cubical partition.}\label{cubefig}
\end{minipage}\par

\vspace{9pt plus 1pt minus 2pt}
\noindent
Filimonov~\cite{F} recorded this lower bound for $d_{3,6}$ in 2014.
In 2026 Tolmachev~\cite{T} used exact arithmetic to verify $480$
covers up to symmetry, narrowing the range to
\[
                 0.81650\approx\sqrt{2/3}=d_6(B)\le d_{3,6}\le0.82843.
\]
We prove that the ball is extremal for six parts.

\begin{theorem}\label{main}
Every set of diameter one in $\R^3$ admits a partition into at most
six parts of diameter at most $\rad=\sqrt{2/3}$. In particular,
\[
                 d_{3,6}=d_6(B)=d_6(\Sigma)=\sqrt{2/3}\approx0.81650.
\]
\end{theorem}

Gale~\cite{Ga} observed in 1953 that every set of diameter one
fits in a regular octahedron with opposite faces one unit apart.
In 1957 Heppes~\cite{H57} and Gr\"unbaum~\cite{Gr} used a truncation of this
octahedron for four parts. For six parts, both the octahedron and the
symmetric truncation in Section~\ref{square} have
$d_6=\sqrt3/2>\sqrt{2/3}$.

We let the set determine where to cut each edge. Consider a square
formed by four edges of the octahedron. The two sides adjacent to
a given edge are $\sqrt{3/2}$ apart. A set of diameter one that
comes close to one of them must therefore stay away from the other.
In this case we move the cut towards the nearer side.
The same affine function of two support values, each subject to a
lower cutoff, determines all twelve cuts.

\subsection{Extremal sets and finite sets}
Call $X$ \emph{extremal} if $\diam X=1$ and $d_6(X)=\rad$.
The eight face centres form a cube. In each part only the diagonals
of one cube face can realize the bound. The twelve diagonals form
two regular tetrahedra, each with one edge on each face.
In Section~\ref{stability} we rotate them independently to study
equality.

\begin{theorem}\label{rigid}
There is an absolute constant $r>0$ such that every compact extremal
set contains eight closed spherical caps of angular radius $r$ on
a common sphere of diameter one. Their centres are the vertices
of a cube inscribed in that sphere.
\end{theorem}

Voronov~\cite{V} asked for which dimensions and numbers
of parts a finite set attains the optimum. Theorem~\ref{rigid}
rules this out for $(3,6)$. We determine the order of the gap.

\begin{theorem}\label{finite}
For each integer $N\ge2$ let $M_N=\max\{d_6(F):F\subset\R^3,\ \diam F=1,\ |F|\le N\}$.
There are absolute constants $c,C>0$ such that
\[
               cN^{-1/2}\le\rad-M_N\le CN^{-1/2}.
\]
\end{theorem}

The maximum exists. On the compact space of $N$-tuples of diameter
one with first point fixed, $d_6$ is a minimum of finitely many
continuous functions, one per labelling. Repeated points may take
the label of their first occurrence.

\subsection{Removing a cap}
Let $\sphere$ be the unit sphere. For $n\in\sphere$ and
$0\le\beta\le\pi$ write
\[
 T_\beta=\{u/2:u\in\sphere,\ \ip un\le\cos\beta\},\qquad
 K_\beta=\conv T_\beta.
\]
The plane $\ip xn=\tfrac12\cos\beta$ cuts an open cap of angular
radius $\beta$ from $\Sigma$ and leaves
$K_\beta=B\cap\{x:\ip xn\le\tfrac12\cos\beta\}$ in the ball.
Let $\theta=\arccos(-1/3)$ be the angle subtended at the centre
by an edge of an inscribed regular tetrahedron. Put
\[
         \alpha=\pi-\tfrac32\theta
                =\arccos\frac{5}{3\sqrt3}\approx15.79^\circ.
\]

\begin{theorem}\label{cap}
For $0\le\beta\le\alpha$ we have $d_6(T_\beta)=d_6(K_\beta)=\rad$.
For $\alpha<\beta\le\pi$ we have $d_6(T_\beta)\le d_6(K_\beta)<\rad$.
There are nonspherical extremal bodies of constant width one
with $C^\infty$ boundary and positive Gauss curvature.
\end{theorem}

At the critical angle, a smaller bound would force at least four
closed pieces to meet the cut circle, leaving too few to cover a
parallel in the opposite hemisphere (Section~\ref{lower}).
For the converse we deform the cubical partition. The same deformation
leads to a restriction on any two missing points.

\begin{corollary}\label{inball}
If $X\subset B$ is extremal, its closed convex hull contains the
concentric ball of radius $5/(6\sqrt3)$. This radius is best possible.
Suppose in addition that $X$ is compact. Then no pair in
$\Sigma\setminus X$ has angular distance in
$[2\alpha,\theta]\cup[2\pi-2\theta,\pi]$. In particular, $X$
meets every antipodal pair on $\Sigma$, and
\[
 \frac{\operatorname{area}(X\cap\Sigma)}{\operatorname{area}(\Sigma)}
 \ >\ \cos\alpha=\frac{5}{3\sqrt3}>0.96225 .
\]
\end{corollary}

\section{A partition determined by twelve support values}\label{construct}

In Sections~\ref{construct} and~\ref{stability} we multiply lengths
by $W=2/\sqrt3$ so that the vertices of the octahedron are unit
vectors. The target diameter is now $D=W\rad=2\sqrt2/3$. Taking
the closure and translating, we may assume that our set $K$ is
compact of diameter $W$ and contains $0$. Put
\[
 \oct=\{y:\norm y_1\le1\},\quad
 \lab=\{\pm e_1,\pm e_2,\pm e_3\},\quad
 \signs=\{\pm1\}^3,\quad a_\sigma=\sigma/3 .
\]
Opposite faces of $\oct$ are $W$ apart. Its six vertices label the
parts. Its eight face centres $a_\sigma$ form a cube. The four centres of each parity
$\chi(\sigma)=\sigma_1\sigma_2\sigma_3$ form a regular tetrahedron
of edge length $D$.

\subsection{Placing the set in the octahedron}
We need Gale's enclosure together with control of its centre as
the frame rotates. For $R\in\SO(3)$ let $m_\sigma$ be the midpoint
of the range of $\ip{x}{R\sigma}$ on $K$. Write $\signs_s=\{\sigma\in\signs:\chi(\sigma)=s\}$,
$s=\pm1$, and put
\[
 t(R)=\tfrac14\sum_{\sigma\in\signs_+}m_\sigma,\qquad
 c(R)=\tfrac14\sum_{\sigma\in\signs_+}m_\sigma R\sigma .
\]
The four vectors in $\signs_+$ sum to zero, and distinct ones
have scalar product $-1$. Also $m_{-\sigma}=-m_\sigma$ and each
range has length at most $\sqrt3W=2$. Hence
\begin{equation}\label{support}
 m_\sigma-\ip{c(R)}{R\sigma}=\chi(\sigma)t(R),\qquad
 \ip{x-c(R)}{R\sigma}\le1+\chi(\sigma)t(R)
 \quad(x\in K,\ \sigma\in\signs).
\end{equation}
Thus the four midplanes $\ip{x}{R\sigma}=m_\sigma$,
$\sigma\in\signs_+$, pass through $c(R)$ exactly when $t(R)=0$.
Call such a frame \emph{balanced}. We measure the distance between two
frames by the angle of the relative rotation. Both $c$ and $t$ are
uniformly Lipschitz since $\norm x\le W$ on $K$. A quarter turn about
any frame axis interchanges the parities and reverses the sign of $t$,
so a balanced frame exists by continuity.

For Theorem~\ref{main} we need only a balanced frame, but for
equality we need the following enclosure whenever $|t(R)|\le 1/50$.
\begin{equation}\label{place}
        Y=\frac{R^{-1}(K-c(R))}{1+|t(R)|}
        \subset\{p\in\oct:\norm p_\infty\le0.93\}.
\end{equation}
Only the coordinate bound needs proof. In signed coordinates take
$p_1=\norm p_\infty$ and let $q_\pm$ minimize the functionals with
vectors $v_\pm=(1,\pm1,\pm1)$ on $Y$. Put $M=(q_++q_-)/2$ and
$u=\norm{q_+-q_-}/2\le W/2$. The midpoint of either range has
absolute value at most $|t|$ by \eqref{support}. Adding the two
inequalities $\ip p{v_\pm}+\ip{q_\pm}{v_\pm}\le2|t|$ gives
$p_1+M_1\le\sqrt2\,u+2|t|$. Also
$\norm{p-M}^2+u^2\le W^2$ by the parallelogram identity. Hence
\[
 2p_1\le\sqrt2\,u+\sqrt{W^2-u^2}+2|t|
 \le 1+\sqrt{2/3}+2|t|<1.86 ,
\]
where the middle expression increases on $[0,W/2]$.

\subsection{The obstruction on a square}\label{square}
The rule that chooses a label $e$ with $\ip pe=\norm p_\infty$
partitions $\oct$ into sets of diameter at most one, since
$\norm p^2\le\norm p_\infty\norm p_1$ gives $\norm{p-e/2}\le1/2$.
This bound is best possible even on the smaller polytope
$\oct\cap\{p:\norm p_\infty\le4/5\}$.

Indeed, in a closed cover of the truncation by six sets of diameter
less than one, the points $4e/5$ would force six distinct labels.
Take the square with cyclic vertices $e,f,-e,-f$, where
$e,f\in\lab$ are perpendicular. Along the segment $(1-u)e+uf$,
$1/5\le u\le4/5$, only $e,f$ can occur. The other four marked points are at squared
distance at least $1/2+16/25$. At either endpoint only the nearer
label can occur, as the other marked point is a unit away. Connectedness gives
a point with both labels on each side. For cyclic vertices $v_i$
of the square write these points as $q_i=(1-u_i)v_i+u_iv_{i+1}$.
Since $q_{i-1},q_i$ have label $v_i$, projection onto
$v_{i+1}=-v_{i-1}$ gives $1>\norm{q_i-q_{i-1}}\ge1-u_{i-1}+u_i$.
This would give $u_i<u_{i-1}$ for every cyclic index $i$.
Thus both polytopes require diameter $1/W=\sqrt3/2$ in the original scale.

\subsection{Moving the cuts}\label{cuts}
If $Y$ comes close to $e(-f)$, we want to shorten the portion
of $ef$ assigned to $e$. For each edge $ef$ put
\[
 s_{ef}=\max\{0.70,\max_{p\in Y}\ip p{e+f}\},\qquad
 m(t)=\tfrac25(0.85-t).
\]
We have $s_{ef}\le1$ and $s_{ef}+s_{-e,-f}\le1.70$. Before the
cutoff the sum is at most $\sqrt2 W<1.70$, and raising one value
to $0.70$ preserves the bound. Since $0.70>2/3$, all twelve
inequalities $\ip p{e+f}\le s_{ef}$ hold near every face centre.

Write $p=xe+yf+zg$ in a signed coordinate basis with
$x,y\ge z\ge0$, resolving ties arbitrarily. Only $e$ and $f$
are candidates. Allow label $e$ if
\begin{equation}\label{rule}
            x-y\ge -m(s_{e,-f})(x+y-2z).
\end{equation}
For $f$ interchange $e,x$ with $f,y$. The two supports used here
are in opposite directions. Since $0.85=1.70/2$, we have
$m(s_{e,-f})+m(s_{f,-e})\ge0$, so at least one label is allowed.

On $ef$ the label $e$ is allowed up to $f$-coordinate
$(1+m(s_{e,-f}))/2$, and $f$ from $(1-m(s_{f,-e}))/2$ onwards.
We may mark any point $J$ in the overlap of these intervals.
Choosing the midpoint of the overlap gives the affine rule
\[
 J=(1-v)e+vf,\qquad v=\tfrac12+\tfrac1{10}(s_{f,-e}-s_{e,-f}).
\]
Thus $0.47\le v\le0.53$. We chose the slope of $m$ so that at the
corner $s_{ef}=s_{e,-f}=1$ of the parameter square the two extreme
points allowed for $e$ on these edges are only $1+m(1)=0.94<D$ apart.

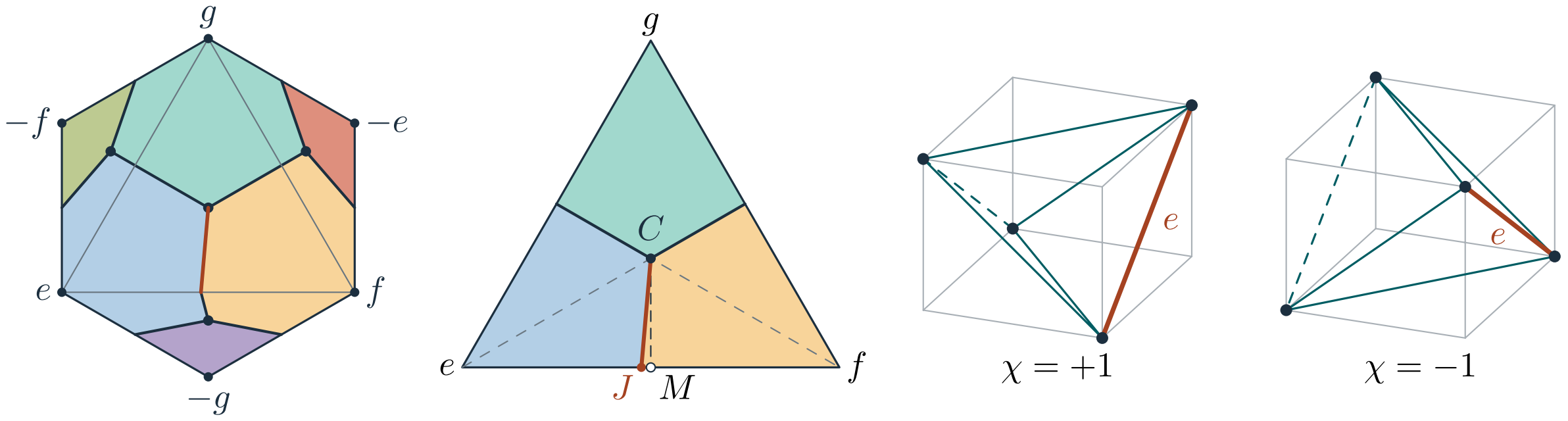
\begin{figure}[htbp]
\centering\small
\begin{tikzpicture}[font=\small,line cap=round,line join=round,>=Stealth]
\begin{scope}[xshift=-5.92cm,scale=1.70]
  \foreach \p/\ang in {E/210,F/330,G/90,NE/30,NF/150,NG/270}
    \coordinate (\p) at (\ang:1);
  \foreach \u/\v/\w/\cu/\cv/\cw/\fracUV in
      {E/F/G/west/east/north/.475,E/F/NG/west/east/south/.475,
       G/E/NF/north/west/fareast/.50,F/G/NE/east/north/farwest/.50}{
    \coordinate (P) at (barycentric cs:\u=1,\v=1,\w=1);
    \coordinate (I) at ($(\u)!\fracUV!(\v)$);
    \coordinate (K) at ($(\v)!.5!(\w)$);
    \coordinate (L) at ($(\w)!.5!(\u)$);
    \fill[\cu] (\u)--(I)--(P)--(L)--cycle;
    \fill[\cv] (\v)--(K)--(P)--(I)--cycle;
    \fill[\cw] (\w)--(L)--(P)--(K)--cycle;
    \draw[ink,line width=.78pt] (I)--(P)--(K) (P)--(L);
    \fill[ink] (P) circle(.87pt);
  }
  \draw[ink!66,thin] (E)--(F)--(G)--cycle;
  \draw[ink,semithick] (G)--(NF)--(E)--(NG)--(F)--(NE)--cycle;
  \draw[clay,line width=1.05pt] (0,0)--($(E)!.475!(F)$);
  \foreach \p/\where/\txt in {E/left/e,F/right/f,G/above/g,
                  NE/right/{-e},NF/left/{-f},NG/below/{-g}}{
    \fill[ink] (\p) circle(.78pt) node[\where,inner sep=2.8pt] {$\txt$};}
\end{scope}
\begin{scope}[xshift=-1.47cm,yshift=-.51cm,scale=2.19]
  \coordinate (E) at (210:1);
  \coordinate (F) at (330:1);
  \coordinate (G) at (90:1);
  \coordinate (C) at (0,0);
  \coordinate (M) at ($(E)!.5!(F)$);
  \coordinate (J) at ($(E)!.475!(F)$);
  \coordinate (L) at ($(E)!.5!(G)$);
  \coordinate (K) at ($(F)!.5!(G)$);
  \fill[west] (E)--(J)--(C)--(L)--cycle;
  \fill[east] (F)--(K)--(C)--(J)--cycle;
  \fill[north] (G)--(L)--(C)--(K)--cycle;
  \draw[ink,semithick] (E)--(F)--(G)--cycle;
  \draw[ink!65,thin,dashed] (E)--(C)--(F);
  \draw[ink,line width=.8pt] (L)--(C)--(K);
  \draw[densely dashed,ink] (C)--(M);
  \draw[clay,line width=1.15pt] (C)--(J);
  \fill[clay] (J) circle(.59pt) node[below left,inner sep=2pt] {$J$};
  \fill[ink] (C) circle(.65pt) node[above,inner sep=5.1pt] {$C$};
  \filldraw[fill=white,draw=ink] (M) circle(.58pt)
      node[below right,inner sep=2pt] {$M$};
  \node[left,inner sep=1.8pt] at (E) {$e$};
  \node[right,inner sep=1.8pt] at (F) {$f$};
  \node[above,inner sep=1.25pt] at (G) {$g$};
\end{scope}
\begin{scope}[x={(.90cm,-.14cm)},y={(.45cm,.41cm)},z={(0cm,.76cm)}]
\foreach \offset/\p/\tag in {2.62/1/+,6.27/-1/-}{
\begin{scope}[shift={(\offset cm,0cm)}]
\foreach \i in {-1,1}{\foreach \j in {-1,1}{
\draw[ink!38] (-1,\i,\j)--(1,\i,\j) (\i,-1,\j)--(\i,1,\j) (\i,\j,-1)--(\i,\j,1);}}
\coordinate (A) at (1,1,\p);
\coordinate (B) at (1,-1,-\p);
\coordinate (C) at (-1,1,-\p);
\coordinate (D) at (-1,-1,\p);
\draw[sea,semithick] (A)--(D)--(B)--(C)--(A);
\draw[sea,semithick,dashed] (C)--(D);
\draw[clay,line width=1.35pt] (A)--(B);
\ifnum\p=1
  \node[clay] at ($(A)!.5!(B)+(.24cm,0cm)$) {$e$};
\else
  \node[clay] at ($(A)!.5!(B)+(-.12cm,-.15cm)$) {$e$};
\fi
\foreach \pt in {A,B,C,D}{\fill[ink] (\pt) circle(1.7pt);}
\node at (0cm,-1.62cm) {$\chi=\tag1$};
\end{scope}}
\end{scope}
\end{tikzpicture}
\caption{The six patches on $\oct$ and the enlarged face $efg$, with $e=e_1$.
The dashed segment $CM$ ends at the midpoint of $ef$.
For $s_{e,-f}=0.95$ and $s_{f,-e}=0.70$ the midpoint rule gives $J=0.525e+0.475f$.
Two points at distance $D$ in the part labelled $e$ must be the
endpoints of one of the two highlighted edges.}
\label{firstfig}
\end{figure}

On the face $efg$, the sector $x,y\ge z$ is the triangle $efC$,
where $C=(e+f+g)/3$. Both sides of \eqref{rule} vanish at $C$.
By linearity, $e$ is allowed throughout $eCJ$ and $f$ throughout
$fCJ$. Joining each face centre to its three marks gives six patches,
one per vertex (Figure~\ref{firstfig}). Cone them to $0$, intersect
with $Y$ and break ties arbitrarily.

\subsection{Bounding one part}
Fix a label $e$. We enclose all points of this label in a
polytope $P_e$. For each choice of $f,g$ put $S=s_{ef}$, $T=s_{e,-f}$,
$C=(e+f+g)/3$ and
\[
 B(S,T,z)=\tfrac12\big(S-m(T)(S-2z)\big)e+
          \tfrac12\big(S+m(T)(S-2z)\big)f+zg .
\]
Let $P_e$ be the convex hull of the following points over all such choices.
\[
      0,\quad A_f=0.93e+0.07f,\quad C,\quad B(S,T,0),\quad B(S,T,1-S).
\]
Every point of $Y$ allowed label $e$ lies in $P_e$. To see this,
put $E=B(1,T,0)=(1-u)e+uf$, where $u=(1+m(T))/2\in[0.47,0.53]$.
This is the last point of $ef$ allowed label $e$ and need not be
the chosen cut $J$. The sector of $\oct$ given by $x,y\ge z\ge0$
and \eqref{rule} is $\conv\{0,e,C,E\}$. Indeed, subtracting $3zC$
leaves a vector of coordinate sum at most $1-3z$ between the rays
through $e$ and $E$.

For $S<1$ the plane $x+y=S$ meets $0E,CE$ at the two $B$ points
and $0e,Ce$ in $\conv\{0,e,C\}$. For $S=1$ there is no cut and both
$B$ points equal $E$. In either case the part with $x+y\le S$ lies
in the convex hull of $0,e,C$ and the two $B$ points. Only $e$ has
$x>0.93$ among these generators. Since the four $A_f$ span the section
of $\oct$ at $x=0.93$, the cut $x\le0.93$ leaves a subset of $P_e$.

\begin{lemma}\label{pairs}
Among the generators of $P_e$ the only pairs at distance $D$ are
opposite corners of the square of four face centres. Every other
squared distance is at most $D^2-1/1125$.
\end{lemma}
\begin{proof}
First replace both $B$ points by $E$. Apart from the two
diagonals and pairs of points $E$ on $ef,e(-f)$, all squared
distances are at most $0.88$, as the following bounds show
($A=A_f$).
\[
\begin{array}{c|ccc}
 & A&C&E\\ \hline
 0&0.93^2+0.07^2&1/3&0.47^2+0.53^2\\
 A&0.14^2&0.60^2+0.41^2+1/9&0.46^2+0.60^2\\
 C&&4/9&(0.47-1/3)^2+(0.53+1/3)^2+1/9\\
 E&&&0.06^2+2(0.53)^2
\end{array}
\]
For the $C,E$ entry the worst signs give
$(2/3-u)^2+(u+1/3)^2+1/9$, increasing in $u$.
The two $B$ points lie on $0E$ and $CE$, with weights $S$
and $3S-2$ on $E$, both at least $1/10$. Expand any $B$ points
in a comparison as convex combinations. Outside the exceptional
edge pairs, terms involving $E$ are bounded by $0.88$ and the
others by $8/9$. Convexity gives a gap of at least
$(8/9-0.88)/10=1/1125$ whenever a $B$ point occurs.

It remains to compare the $B$ points associated with $ef,e(-f)$.
Take opposite signs of the third coordinate to maximize the
distance. For $z=i(1-S)$ and $w=k(1-T)$ with $i,k\in\{0,1\}$,
the squared distance is
\[
 \tfrac12\big[(S+m(S)(T-2w))^2+(T+m(T)(S-2z))^2\big]+(z+w)^2.
\]
Each expression being squared is affine in either variable with the
other fixed. By separate convexity and symmetry it suffices to check
$(S,T)=(1,1),(1,0.70),(0.70,0.70)$.
The respective maxima over $i,k$ are
$0.94^2$, $(0.994^2+0.76^2)/2+0.30^2$ and $0.706^2+0.60^2$,
all less than $8/9-1/1125$.
\end{proof}

\begin{proof}[Upper bound in Theorem~\ref{main}]
For a balanced frame in \eqref{place}, Lemma~\ref{pairs} and
convexity give $\diam P_e=D$ for each $e$. Restrict the partition
to the original set and undo the scaling. Each part has diameter
at most $D/W=\sqrt{2/3}$. For the reverse inequality see
Heppes~\cite{H} or the proof in Section~\ref{lower}.
\end{proof}

\section{Rotating the two tetrahedra independently}\label{stability}

Give both diagonals of the face-centre square in $P_e$ label $e$.
Each tetrahedron then has one edge of each label. To rotate the
tetrahedra independently, we need to know how close a long pair
in $P_e$ must be to the ends of a single diagonal.

\begin{lemma}\label{linear}
If $p,q\in P_e$ and $\norm{p-q}\ge D-\delta$ for $0\le\delta\le10^{-4}$,
there is an ordered diagonal $a_\sigma,a_\tau$
of this square with
$\norm{p-a_\sigma}+\norm{q-a_\tau}\le L\delta$, where $L=4000$.
\end{lemma}
\begin{proof}
Write $p,q$ as convex combinations of the distinct generators with
coefficients $\lambda_i,\mu_j$. Let $w$ be the sum of
$\lambda_i\mu_j$ over the ordered diagonals. By Lemma~\ref{pairs}
and convexity, $(D-\delta)^2\le D^2-(1-w)/1125$, so
$1-w\le2250D\delta<1/4$. Each generator has at most one partner,
so the largest coefficient in each combination is at least $w$.
These two coefficients correspond to a diagonal, since otherwise
$1-w\ge w^2$.
Each point is within $D(1-w)$ of its dominant generator. The
sum of the two distances is at most
$2D(1-w)\le4500D^2\delta=4000\delta$.
\end{proof}

\subsection{One tetrahedron for a neighbourhood of frames}
Let $X\subset K$ be compact of diameter $W$. We allow $X\ne K$
so that later we can choose frames using a ball containing $X$.
Write $p_\sigma(R)=c(R)+Ra_\sigma$ and let $\mathcal B(R,\eta)$
denote the open ball of radius $\eta$ about $R$ in $\SO(3)$.

\begin{lemma}\label{local}
There are absolute constants $\eta,M,\eps_0>0$ with the following property.
Suppose
\begin{equation}\label{near}
      d_6(X)\ge D-\eps,\qquad 0<\eps\le\eps_0.
\end{equation}
If $|t(R_0)|\le3\eps$, there is a sign $s\in\{+1,-1\}$
such that every $Q\in\mathcal B(R_0,\eta)$ satisfies
\begin{equation}\label{localineq}
 s\,t(Q)\ge-3\eps,\qquad
 |t(Q)|\le3\eps\ \Longrightarrow\
 \max_{\sigma\in\signs_s}\dist(p_\sigma(Q),X)\le M\eps .
\end{equation}
\end{lemma}

\begin{proof}
Suppose the lemma fails. For each $j$ take a counterexample with
$\eta=\eps_0=1/j$ and $M=j$, suppressing the dependence of
$X,K,R_0$ and $\eps$ on $j$. We shall choose a separate frame for
each tetrahedron in which we can shrink it or use a missing vertex.
For each sign choose $Q_s$ within $1/j$ of $R_0$ such that either
\[
  s\,t(Q_s)<-3\eps
  \quad\text{or}\quad
  |t(Q_s)|\le3\eps,\quad \dist(p_\tau(Q_s),X)>j\eps
                  \quad\text{for some }\tau\in\signs_s.
\]
In the second case call $a_\tau$ the missing vertex of sign $s$.

For large $j$ we have $|t(R_0)|\le 3/j<1/50$. In the coordinates
$y=R_0^{-1}(x-c(R_0))/(1+|t(R_0)|)$ of \eqref{place}, mark the
eight disjoint balls of radius $1/100$ about the $a_\sigma$.
Keep the support values and polytopes $P_e$ of this frame fixed.

Outside the balls put $y'=y$. In the ball about $a_\sigma$,
with $s=\chi(\sigma)$, use
\[
 y'=Q_s^{-1}(x-c(Q_s))/\lambda_s,\qquad \lambda_s=1+s\,t(Q_s).
\]
By uniform Lipschitz continuity, $\lambda_s=1+o(1)$ and
$\norm{y'-y}=o(1)$ uniformly. Inside the marked ball, $y'$ has signs $\sigma$ and
$\norm{y'}_1=\ip{y'}\sigma\le1$ by \eqref{support}. Also $\norm{y'}_\infty<0.93$ and the two
largest absolute coordinates sum to at most
$2/3+\sqrt2/100+o(1)<0.70$. Hence \eqref{rule} applied to $y'$
puts $y'$ in the corresponding $P_e$ even if $y'\notin Y$.
Use this rule to label each $x\in X$.

If $a_\tau$ is missing, then in the frame $Q_s$ we have
$\lambda_s\norm{y'-a_\tau}>(j-\sqrt3)\eps$ for every point of
$X$ transformed in this frame, since
$\norm{a_\tau}=1/\sqrt3$ and $|\lambda_s-1|\le3\eps$.
At every other corner $a_\sigma$ of this parity, relabel
all points with $\norm{y'-a_\sigma}\le6L\eps$ by the label of
$a_\sigma a_\tau$. For large $j$ they lie in the corresponding
marked ball. Each of the three distinct labels points
to the missing corner.

For a point of final label $e$ take as representative $a_\sigma$
if relabelled and $y'$ otherwise. In either case it lies in $P_e$
and differs from $y$ by $o(1)$. By \eqref{near}
some pair of the same label in $X$ is at distance greater than
$D-2\eps$. Its representatives are at distance at least $D-o(1)$.
Lemma~\ref{linear} puts the two original $y$-coordinates in the
marked balls at the ends of one diagonal. Hence both points use
the same similarity, with factor $1/\lambda_s$.

If $s\,t(Q_s)<-3\eps$, neither point was relabelled and their
distance in $X$ is at most $D\lambda_s<D-2\eps$. Otherwise
the distance in the primed coordinates exceeds
$(D-2\eps)/(1+3\eps)>D-5\eps$. The representatives are at
least $D-(5+12L)\eps$ apart. By Lemma~\ref{linear} each primed
point is within $L(11+12L)\eps$ of its corner. These are the same
corners as before since distinct corners are at least $2/3$ apart.
For large $j$ the bound for $a_\tau$ excludes the missing corner.
For a relabelled point the diagonal of its new label would end
there. Thus neither point was relabelled. Their representatives
are the primed points, so Lemma~\ref{linear} with deficit $5\eps$
puts both within $5L\eps$ of their corners. Both should have
been relabelled, a contradiction.
\end{proof}

\subsection{A common centre for the limiting tetrahedra}
Under \eqref{near} there is a rotation ball $\mathcal B(R_*,\rho)$
of fixed radius $\rho=\eta/4$ and a single sign $s$ such that
\begin{equation}\label{ball}
 |t(R)|\le3\eps,\qquad
 \max_{\sigma\in\signs_s}\dist(p_\sigma(R),X)\le M\eps
 \qquad(R\in\mathcal B(R_*,\rho)).
\end{equation}
Indeed the open sets $\{t>3\eps\}$ and $\{t<-3\eps\}$ are
interchanged by a quarter turn. If nonempty they are at distance
at least $\eta$, since a shorter geodesic between them would pass
through a balanced frame violating \eqref{localineq} for both signs.
Take $R_*$ midway along a shortest geodesic between their compact
closures. The midpoint is at least $\eta/2$ from each closure.
If both sets are empty take any $R_*$. In either case
$|t|\le3\eps$ throughout $\mathcal B(R_*,\rho)$, so
Lemma~\ref{local} at $R_*$ gives \eqref{ball}.

We next bound the displacement of the centre on this ball. For $R,Q$ in it and
$\sigma\in\signs_s$ take a point of $X$ within $M\eps$ of
$p_\sigma(R)$. Applying \eqref{support} at $Q$ gives
\[
 \ip{c(R)-c(Q)}{Q\sigma}
 \le(3+\sqrt3 M)\eps+\tfrac16\norm{R\sigma-Q\sigma}^2 .
\]
The four left sides sum to zero, so each absolute value is at
most three times the largest right side. Since
$\sum_{\sigma\in\signs_s}(Q\sigma)(Q\sigma)^{\mathsf T}=4I$,
we obtain
\begin{equation}\label{centre}
 \norm{c(R)-c(Q)}\le C\big(\eps+\dist(R,Q)^2\big),\qquad
 \norm{c(R)-c(R_*)}\le C'\sqrt\eps .
\end{equation}
For the second bound subdivide a shortest geodesic from $R_*$
to $R$ into $\lceil\eps^{-1/2}\rceil$ equal steps. Each step
moves the centre by $O(\eps)$ by the first bound.

\begin{proof}[Proof of Theorem~\ref{rigid}]
In the normalization of Section~\ref{construct}, take $K=X$
with $d_6(X)=D$ and let $\eps\downarrow0$ along a sequence
for which the sign is fixed and $R_*\to R_\infty$. Each
$R\in\mathcal B(R_\infty,\rho/2)$ lies in the balls in \eqref{ball}
eventually. By \eqref{centre} and compactness,
\[
 t(R)=0,\qquad c(R)=c(R_\infty),\qquad
 c(R_\infty)+Ra_\sigma\in X\quad(\sigma\in\signs_s).
\]
We claim that the four antipodal points also belong to $X$.
Here it matters that $K=X$. Write $c=c(R_\infty)$ and
$p=c+Ra_\sigma$. By the first identity in \eqref{support},
the range of $\ip{x-c}{R\sigma}$ on $X$ has midpoint zero.
Its maximum is $1$, attained at $p$, so its minimum is $-1$,
attained at some $q\in X$. Now
\[
  2=\ip{p-q}{R\sigma}\le\sqrt3\,\norm{p-q}\le\sqrt3 W=2 .
\]
Equality forces $q=c-Ra_\sigma$. Thus $X$ contains all eight
vertices $c+Ra_\sigma$ for every $R$ in the same rotation ball.
Each vertex sweeps an open cap of angular radius $\rho/2$, and
$X$ contains its closure. Dividing lengths by $W$ gives the result.
\end{proof}

For $K=X$ this argument also gives all eight vertices at any fixed
balanced frame, by letting $\eps\downarrow0$ in Lemma~\ref{local}.
A quarter turn about a prescribed first axis passes through a balanced frame.
Thus for each direction a compact extremal set contains the
vertices of a cube of diameter one with an edge in that direction.

\begin{proof}[Proof of Theorem~\ref{finite}]
Under \eqref{near} there are four caps of fixed angular radius in
which every direction is within $O(\eps)$ of a direction from
$c_*=c(R_*)$ to a point of $X$. Fix $\sigma\in\signs_s$ in \eqref{ball} and set
$n=R_*\sigma/\sqrt3$. For $w$ in a small closed disc $U$ of fixed
radius about $0$ in $n^\perp$, let $R(w)$ be $R_*$ followed by
the shortest rotation carrying $n$ to $u(w)=\sqrt{1-\norm w^2}\,n+w$.
These frames depend continuously on $w$ and lie in the ball
in \eqref{ball}. By \eqref{centre},
$p_\sigma(R(w))-c_*=u(w)/\sqrt3+O(\sqrt\eps)$ uniformly on $U$.

Normalize these vectors and project onto $n^\perp$ to obtain a
continuous map $G(w)=w+O(\sqrt\eps)$. For small $\eps$ the error
is at most half the radius of $U$. Thus for $v\in\tfrac12 U$ the map
$w\mapsto v+w-G(w)$ takes $U$ into itself. Brouwer's fixed point theorem gives
$G(w)=v$ for some $w$. The unit vectors lie in the hemisphere about
$n$ and hence cover a fixed cap. By \eqref{ball}, moving
$p_\sigma(R(w))$ to a nearest point of $X$ changes its direction by
$O(\eps)$, since its distance from $c_*$ is bounded away from zero.

Now take $X=K$ finite. Covering one such cap by $|X|$ caps of
area $O(\eps^2)$ gives $|X|\ge c_0\eps^{-2}$. Let $\eps$ decrease
to $D-d_6(X)$ and divide lengths by $W$ to get the lower bound on
$\rad-M_N$ for small deficits. Larger deficits only affect the constant.

Conversely, for $N\ge4$ extend an antipodal pair in $\Sigma$ to a
maximal set with pairwise distances at least $b=2/\sqrt N$.
Caps of chordal radius $b/2$ have disjoint interiors and area
$\pi b^2/4$ each, so there
are at most $N$ points. Giving each point of $\Sigma$ the label
of a nearest sample yields $\rad\le M_N+2b$. The bound
$\rad-M_N\le4/\sqrt N$ is immediate for $N=2,3$.
\end{proof}

\section{How much of the sphere can be removed?}\label{lower}

We prove $d_6(T_\alpha)\ge\rad$. Doubling lengths, we work on
the unit sphere with angular distance. A chord of length $2\rad$
subtends angle $\theta$. The usual argument on the full sphere
starts with a triple point~\cite[Section~3.1]{F}. Here we compare
the changes of label along the two boundary circles of the annulus
between the cut and the equator (Figure~\ref{capfig}, left).

Let $\phi(u)=\arccos\ip un$. Suppose six closed sets of angular
diameter less than $\theta$ cover the region $\phi\ge\alpha$.
Give each point the labels of all sets containing it.

\subsection{No triple point in the annulus}
For $\alpha\le\phi(p)\le\pi/2$ the whole circle at angular distance
$\theta$ from $p$ lies in the region, since
$\theta-\pi/2>\alpha$. Indeed $\theta>3\pi/5$ by
$\cos(3\pi/5)=(1-\sqrt5)/4$. Complete $p$ to a regular inscribed
tetrahedron. If $p$ has at least three labels, the other three
vertices on the circle must each have just one label, all distinct.
Rotate the tetrahedron about $p$ through $2\pi/3$. Each moving
vertex keeps its label by closedness and connectedness, yet the
rotation permutes the three vertices cyclically. This is impossible.

\subsection{Four labels must reach the cut}\label{circle}
Subdivide the annulus by meridians and parallels, split each cell
into two triangles and give each vertex one of its labels. If the mesh
is sufficiently fine, every triangle uses at most two labels. Otherwise
vertices with three fixed distinct labels would converge along a
subsequence to a triple point by closedness.

On either boundary circle, traversed in increasing longitude, let
$m_{ij}$ count the steps $i\to j$ minus the steps $j\to i$.
These counts agree on the two circles. Indeed each triangle
contributes zero, and on summing over coherently oriented triangles
the interior edges cancel while the boundary circles are traversed
in opposite senses.

Longitudes at pairwise circular distances at most $d<2\pi/3$
lie in an arc of length $d$. Indeed, lift them to within $d$ of
any one of them. Two lifts differ by at most $2d<2\pi-d$, hence
by at most $d$.

On the equator take $d=\theta$ and assign to each label present
the midpoint of such an arc covering its trace. Lift the grid
longitudes through one full turn and take the nearest lift of
each corresponding midpoint. The error at each vertex is at most
$\theta/2$. For longitude mesh $h<2\pi/3-\theta$, successive
midpoint differences have absolute value at most $\theta+h<2\pi/3$.
They are therefore the principal increments $\Delta_{ij}$ from
midpoint $i$ to midpoint $j$. Their sum is $2\pi$, since the last
lift exceeds the first by $2\pi$. Thus
$2\pi=\sum_{i<j}m_{ij}\Delta_{ij}$, summing over pairs of labels
that occur consecutively on the equator.

If at most three labels reached the cut, the nonzero counts on
the equator could involve only these labels. Since some $m_{ij}\ne0$
and $\sum_jm_{ij}=0$, after relabelling $m_{12}=m_{23}=m_{31}\ne0$.
But the sum of the three oriented increments is a multiple
of $2\pi$ of absolute value less than $2\pi$, hence zero. This
contradicts the preceding identity.

Thus at least four labels meet the cut. None can meet the circle
$\phi=\alpha+\theta=\pi-\theta/2$, since the two polar angles
differ by $\theta$. Opposite points of this circle
are at angular distance $\theta$. Two closed sets of angular diameter
less than $\theta$ cannot cover it. They would meet by connectedness,
leaving the opposite of a common point uncovered. This proves
$d_6(T_\alpha)\ge\rad$. By inclusion and Theorem~\ref{main},
$d_6(T_\beta)=d_6(K_\beta)=\rad$ for $\beta\le\alpha$.

\subsection{Smooth extremizers of constant width}
At diameter two, perturb the support function of the ball.
Take a nonzero smooth odd function $f$ on
the sphere supported strictly inside the two caps of radius $\alpha$
about $\pm n$, nonpositive in the northern cap. For small $t>0$ put
\[
 h(u)=1+tf(u),\qquad p(u)=h(u)u+t\nabla_{\sphere}f(u).
\]
Then $h$ is the support function of $\conv p(\sphere)$. Indeed
$h(v)-\ip{p(u)}v=(1/2+O(t))\norm{u-v}^2$ uniformly, by Taylor's
formula for the extension of $f$ constant on rays near the sphere
and compactness away from the diagonal. The inequality is strict for $u\ne v$,
so $p$ is injective and $p(u)$ is the unique support point with
normal $u$. Every boundary point has a supporting normal.
In the tangential derivative of $p$ the normal components cancel,
leaving $I+t(fI+\nabla_{\sphere}^2 f)$. This is positive definite
for small $t$, giving a smooth boundary of positive Gauss curvature.

On the support of the northern bump the support function of
$2T_\alpha$ is bounded away from one by compactness, since the
maximizer on the full sphere is missing. Elsewhere $h\ge1$.
Thus the body contains $2T_\alpha$ for small $t$. Its width is $h(u)+h(-u)=2$.
It cannot be a translated ball, since $f$ vanishes on an open set
but is nonzero. Rescale by $1/2$ and apply Theorem~\ref{main}.

\section{Two missing points}\label{capup}

Suppose a compact $X\subset B$ misses two points of $\Sigma$ at
angular distance $2\alpha$. To prove $d_6(X)<\rad$, we cover
$\Sigma$ by six regions of diameter $\rad$, then use the two
omissions to eliminate all \emph{critical pairs}, those at distance $\rad$.

\subsection{A deformed cube}
Place a cube with two opposite edges horizontal, one at the top
and one at the bottom. Rotate the inscribed tetrahedra in opposite
directions about the horizontal axis perpendicular to the top edge.
A turn of $\delta=\theta-\pi/2$ towards the north pole brings both
ends of this edge from polar angle $(\pi-\theta)/2$ to $\alpha$.

Returning to diameter one, use coordinates $p=(x,y,z)$ for the point
$(\sqrt2 x,\sqrt2 y,z)/(2\sqrt3)$, and similarly for $q=(x',y',z')$.
Put
\[
 [p,q]=2xx'+2yy'+zz',\qquad E=\{p:[p,p]=3\}.
\]
Thus $E$ represents $\Sigma$, and the squared distance between
$p,q\in E$ is $(3-[p,q])/6$. We need $[p,q]\ge-1$ in each
region. Since $\sin\delta=1/3$, the eight vertices are the images of
\[
        P=(1/3,0,5/3),\quad R=(2/3,1,-1/3),\quad Q=(1,0,-1)
\]
under the sign changes $J_x,J_y$ in $x,y$. The polar angle of $P$
is $\arccos(5/(3\sqrt3))=\alpha$, so $P,J_xP$ are $2\alpha$ apart.
By rotating $X$ we may assume that it misses both.

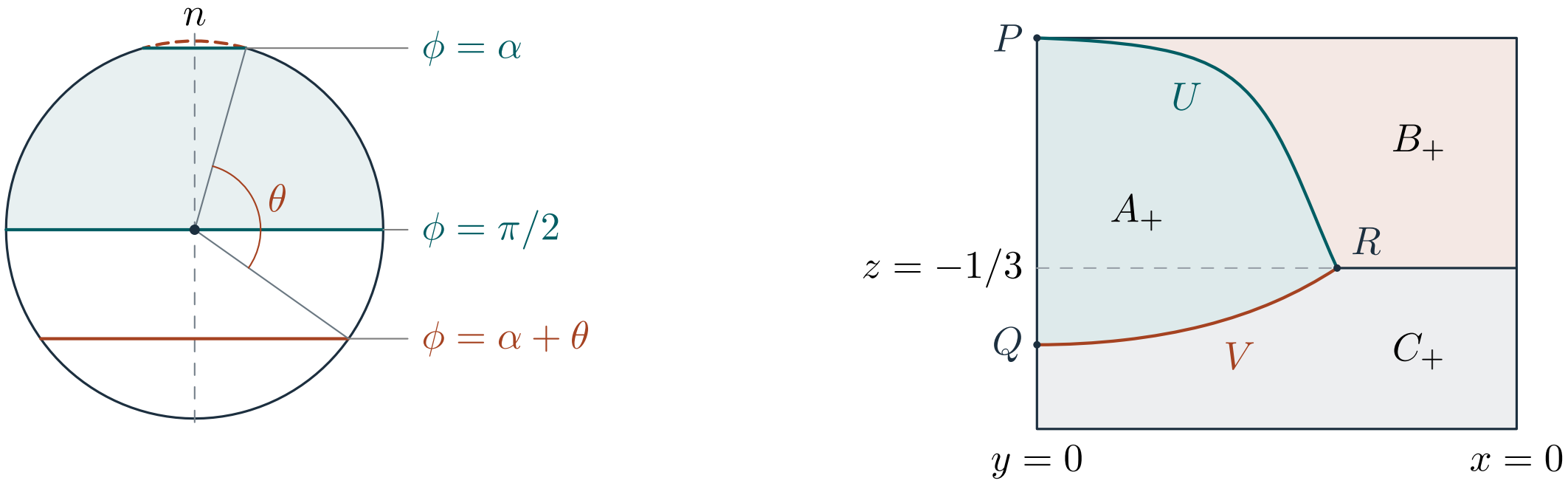
\begin{figure}[htbp]
\centering\small
\begin{tikzpicture}[font=\small,line cap=round,line join=round,>=Stealth]
\begin{scope}[scale=1.69]
\pgfmathsetmacro{\al}{acos(5/(3*sqrt(3)))}
\pgfmathsetmacro{\th}{acos(-1/3)}
\pgfmathsetmacro{\pa}{90-\al}
\pgfmathsetmacro{\pb}{90-\al-\th}
\fill[sea!9] (\pa:1) arc (\pa:0:1)--(-1,0) arc(180:180-\pa:1)--cycle;
\draw[ink,semithick] (180-\pa:1) arc (180-\pa:360+\pa:1);
\draw[clay,thick,densely dashed] (\pa:1) arc (\pa:180-\pa:1);
\draw[ink!60,dashed] (0,-1.02)--(0,1.04);
\draw[sea,thick] (\pa:1)--(180-\pa:1) (1,0)--(-1,0);
\draw[clay,thick] (\pb:1)--(180-\pb:1);
\draw[ink!65] (\pa:1)--(0,0)--(\pb:1);
\draw[clay,thin] (\pa:.35) arc(\pa:\pb:.35);
\node[clay,fill=sea!9,inner sep=.3pt] at (21:.47) {$\theta$};
\node[above] at (0,1.01) {$n$};
\fill[ink] (0,0) circle(.78pt);
\draw[gray] (\pa:1)--(1.13,{cos(\al)}) node[right,sea] {$\phi=\alpha$};
\draw[gray] (1,0)--(1.13,0) node[right,sea] {$\phi=\pi/2$};
\draw[gray] (\pb:1)--(1.13,{sin(\pb)}) node[right,clay] {$\phi=\alpha+\theta$};
\end{scope}
\begin{scope}[xshift=7.55cm,x=4.3cm,y=1.03cm]
\coordinate (P) at (0,1.666667);
\coordinate (Q) at (0,-1);
\coordinate (R) at (.625666,-.333333);
\def\upperboundary{(P)
  .. controls (0,1.666667) and (0.004225,1.666016) .. (0.011914,1.664714)
  .. controls (0.019604,1.663411) and (0.030677,1.661458) .. (0.043569,1.658854)
  .. controls (0.056461,1.65625) and (0.071123,1.652995) .. (0.086216,1.649089)
  .. controls (0.10131,1.645182) and (0.116836,1.640625) .. (0.132014,1.635417)
  .. controls (0.162371,1.625) and (0.191132,1.611979) .. (0.216677,1.596354)
  .. controls (0.242222,1.580729) and (0.264769,1.5625) .. (0.284781,1.541667)
  .. controls (0.324805,1.5) and (0.355038,1.447917) .. (0.380435,1.385417)
  .. controls (0.405831,1.322917) and (0.426346,1.25) .. (0.444566,1.166667)
  .. controls (0.481005,1) and (0.508428,0.791667) .. (0.535815,0.541667)
  .. controls (0.549509,0.416667) and (0.563059,0.28125) .. (0.577538,0.135417)
  .. controls (0.592017,-0.010417) and (0.607302,-0.166667) .. (R)}
\def\lowertail{
  .. controls (0.584857,-0.444444) and (0.542088,-0.541667) .. (0.496188,-0.625)
  .. controls (0.450287,-0.708333) and (0.401222,-0.777778) .. (0.348626,-0.833333)
  .. controls (0.29603,-0.888889) and (0.239865,-0.930556) .. (0.181161,-0.958333)
  .. controls (0.122456,-0.986111) and (0.061259,-1) .. (Q)}
\def\lowerboundary{(R) \lowertail}
\fill[sea!13] \upperboundary \lowertail --cycle;
\fill[clay!12] \upperboundary --(1,-.333333)--(1,1.666667)--cycle;
\fill[ink!8] \lowerboundary --(0,-1.73205)--(1,-1.73205)--(1,-.333333)--cycle;
\draw[ink,semithick] (0,-1.73205) rectangle (1,1.666667);
\draw[ink!45,dashed] (0,-.333333)--(R);
\draw[ink,semithick] (R)--(1,-.333333);
\draw[sea,thick] \upperboundary;
\draw[clay,thick] \lowerboundary;
\node[sea] at (.312,1.16) {$U$};
\node[clay] at (.422,-1.095) {$V$};
\foreach \p/\pos in {P/left,Q/left,R/above right}{
 \fill[ink] (\p) circle(.94pt) node[\pos] {$\p$};}
\node at (.21,.146) {$A_+$};
\node at (.797,.758) {$B_+$};
\node at (.797,-1.06) {$C_+$};
\node[below] at (0,-1.76) {$y=0$};
\node[below] at (1,-1.76) {$x=0$};
\node[left] at (0,-.33333) {$z=-1/3$};
\end{scope}
\end{tikzpicture}
\caption{The three parallels used in the lower bound (left) and the regions
below the critical cut in the quadrant $x,y\ge0$ (right). Longitude
increases from left to right. The arcs $U$ and $V$ join $P$ to $R$
and $R$ to $Q$, respectively.}\label{capfig}
\end{figure}

In the quadrant $x,y\ge0$ of $E$, draw the two arcs
\[
 U:\ 12x-10y-3z=-1,\quad -1/3\le z\le5/3,\qquad
 V:\ 2x+z=1,\quad -1\le z\le-1/3 .
\]
They join $P$ to $R$ and $R$ to $Q$, respectively. Let $b(z)$
be the first coordinate on the appropriate arc at height $z$.
We verify below that it is well defined. The following six closed
regions, with $s=\pm1$, cover $E$ (Figure~\ref{capfig}).
\[
\begin{array}{c|l}
 A_s & -1\le z\le5/3,\quad sx\ge b(z)\\
 B_s & sy\ge0,\quad\text{either } z\ge5/3
           \text{ or } (-1/3\le z\le5/3,\ |x|\le b(z))\\
 C_s & sy\ge0,\quad z\le-1/3,\quad 2|x|+z\le1
\end{array}
\]

\subsection{Bounding the regions by two tangent triangles}
We chose the planes of $U,V$ by prescribing the intersections $H,L$
of the respective endpoint tangents. In addition to tangency,
we impose one equality in the diameter bound after reflection
for each triangle. This gives
\[
 [P,H]=[R,H]=3,\quad [H,J_yR]=-1,\qquad
 [Q,L]=[R,L]=3,\quad [L,J_xQ]=-1.
\]
Thus $H=(12/11,1,15/11)$ and $L=(1,2/3,-1)$. The planes of
$PHR,RLQ$ are those of $U,V$, and
\[
        U\subset\conv\{P,H,R\},\qquad V\subset\conv\{R,L,Q\}.
\]
Indeed, for $(I,J,K)=(P,H,R)$ or $(R,L,Q)$ we have
$[I,J]=[K,J]=3<[J,J]$. For $w\in IK$ the point
$(1-h)w+hJ$ lies on $E$ precisely when
$h^2([J,J]-3)=(1-h)^2(3-[w,w])$. This determines a unique $h\in[0,1]$.
As $w$ traverses the chord, the point traces a continuous arc from $I$ to $K$.
At fixed height the plane equation gives at most one point in
the quadrant, since $x$ increases as $y$ decreases.

At fixed heights, minimize $[p,q]$ in $A_+$ by taking opposite
signs of $y$ and the least allowed $x$. In $B_+$ for $z,z'\le5/3$,
take opposite signs of $x$ and the largest allowed $|x|$.
Since $b(z)>0$, in both cases a minimum requires $|x|=b(z)$
and $|x'|=b(z')$. It suffices to check the vertices of the two triangles.
The tables give $1+[p,J_y q]$ and $1+[p,J_x q]$, respectively.

\[
\renewcommand{\arraystretch}{1.15}
\begin{array}{c|ccccc}
 & P&H&R&L&Q\\ \hline
 P&4&4&8/9&0&0\\
 H&4&392/121&0&16/33&20/11\\
 R&8/9&0&0&4/3&8/3\\
 L&0&16/33&4/3&28/9&4\\
 Q&0&20/11&8/3&4&4
\end{array}
\qquad
\begin{array}{c|ccc}
 & P&H&R\\ \hline
 P&32/9&28/11&0\\
 H&28/11&300/121&12/11\\
 R&0&12/11&20/9
\end{array}
\]
Bilinearity gives $[p,q]\ge-1$. An interior arc point uses all three
vertices of its triangle with positive weights, and no column
vanishes on all three. Call the images of a vertex under the sign
changes, including itself, its \emph{copies}. In $A_+$ equality is
possible only for $\{P,Q\}$ and $\{R,J_yR\}$. In $B_+$ with
$z,z'\le5/3$ it requires a copy of $P$ and a copy of $R$.

For $p\in B_+$ with $z\ge5/3$, we have $|x|\le1/3$ and
$4|x|+z\le3$, with equality only at $P,J_xP$. Indeed
$2|x|+5z\le9$ by Cauchy--Schwarz against a top vertex.
Against $q\in B_+$ with $z'\ge0$ the product is at least
$-(2/3)\sqrt{3/2}>-1$. Otherwise a minimum at height
$z'$ is attained on $U$ or $J_xU$. For $P,H$ and their images under
$J_x$ the same strict estimate applies, since $12/11<\sqrt{3/2}$.
For $R$ and $J_xR$ the product is at least $-(4|x|+z)/3$.
Thus there are no new critical pairs.

For $p,q\in C_+$ with $z,z'\ge-1$,
\[
 [p,q]\ge-\tfrac12(1-z)(1-z')+zz'
       =-1+\tfrac12(1+z)(1+z').
\]
If $z\le-1$, then $[p,q]\ge-2|x'|-z'\ge-1$, strictly for
$z<-1$ since $z'<0$. Equality requires one endpoint at $z=-1$
with $|x|=1$, hence a copy of $Q$. The other lies on $V$ up to
reflection. All statements apply symmetrically to the other signs.

\subsection{Breaking all equalities}
Join each region to the origin by segments and intersect with $X$.
By convexity and $1/2<\rad$, only pairs on $\Sigma$ can attain
$\rad$. Since both copies of $P$ are absent, the two $B$ pieces
have diameter strictly below $\rad$ by compactness.
We assign diameter zero to empty pieces.

\smallskip\noindent\emph{Transferring a neighbourhood.}
Let $F$ be a compact piece of diameter at most $\rad$ and let
$a\in F$ have no critical partner in $F$. By compactness,
$\gamma=\rad-\max_{x\in F}\norm{x-a}>0$. Choose
$0<b<\min\{\gamma,\rad/2\}$. Add the closed $b$-neighbourhood of
$a$ in $X$ to $F$ and remove the open one from all other pieces.
This preserves compactness and coverage. Distances from a new point
to the old piece are at most $\rad-\gamma+b<\rad$, and distances
between new points are at most $2b<\rad$. For several transfers
list all distinct centres in advance. Proceed successively, computing
$\gamma$ for the current receiving piece and keeping each radius
below half the minimum distance between centres.

Transfer each copy of $R$ present in $X$ to the $B$ piece
containing it. The $A$ pieces now have no critical pairs, since
each such pair needed a copy of $P$ or two copies of $R$.
Next transfer the copies of $Q$ to their $A$ pieces. This removes
all remaining critical pairs from the $C$ pieces. The six pieces
are compact, so the largest diameter is strictly less than $\rad$.

For $\beta>\alpha$, $K_\beta$ misses both top points, proving
Theorem~\ref{cap}. If $\overline{\conv X}$ failed to contain
$(\cos\alpha)B$, strict separation would put $X$ in such a
$K_\beta$. This proves the concentric ball bound in
Corollary~\ref{inball}, with equality for $K_\alpha$.

\section{Two intervals of forbidden angles}\label{angle}

To vary the separation of the two missing points, we interpolate
between the cover of Section~\ref{capup} and its reflection in $z=0$
by moving the endpoints of intervals on parallels.

\subsection{Sections by parallels}
Use the $y$-axis as polar axis. Write
$(\sqrt2 x,z)=r(\cos\lambda,\sin\lambda)$ with
$r=\sqrt{3-2y^2}$. For $|y|\le1$ let $u,v\in[-\pi/2,\pi/2]$ be the longitudes
of the points of $U,V$ at level $|y|$, respectively.
These points are unique. Indeed each slice at $0<y<1$
of either tangent triangle joins an interior point of the chord
to a point on one of the tangent segments, hence crosses $E$
once. Also $v\le-\delta\le u$, by the positions of the vertices
relative to the plane $2z=-x$.

Thus $A_+$ has interval $[v,u]$, $A_-$ its reflection in $x=0$, and the other intervals are
\[
             B_s:\ [u,\pi-u],\qquad C_s:\ [-\pi-v,v],
                   \qquad sy\ge0 .
\]
Indeed, on $x\ge0$ the height $z$ increases with longitude.
At $z=-1/3$ we have $x^2=13/9-y^2>4/9$ for $|y|<1$, so this
point lies strictly in $A_+$. At level $|y|$ the unique crossings of
$V$ and $U$ delimit $[v,u]$. At $|y|=1$ they coincide at $u=v=-\delta$.
On each $A$ region, $|y|$ is at most its value on the corresponding
arc at the same height, hence at most one.
For $1<|y|<5/(3\sqrt2)$ only $B_s,C_s$ remain, with
$u=v=\arcsin(-1/(3r))$ at $z=-1/3$.
For $|y|\ge5/(3\sqrt2)$ give the whole parallel (even a pole)
both labels $B_s,C_s$ with $sy>0$. Here $r\le\sqrt2/3$, so
$2yy'-rr'\ge-\sqrt{2/3}>-1$ whenever $yy'\ge0$.

\subsection{Interpolation}
Replace $(u,v)$ by
\[
             (u_t,v_t)=(1-t)(u,v)+t(-v,-u),\qquad 0\le t\le1 .
\]
Continuity and the convention near the poles give a closed cover.
At $t=0$ the extra labels near the poles add no critical pairs to
the original cover. At $t=1$ we get its reflection in $z=0$ with
$B_s,C_s$ interchanged.

Fix a label present at two levels $y,y'$. If
$\max\{|y|,|y'|\}\ge5/(3\sqrt2)$, the label is $B_s$ or $C_s$,
so $yy'\ge0$ and the strict estimate above applies. Elsewhere
$rr'>0$ and $[p,q]=2yy'+rr'\cos(\lambda-\lambda')$. We need
only consider $2yy'-rr'\le-1$.

Use real intervals, taking $[\pi-u_t,\pi-v_t]$ for $A_-$.
At $t=0,1$ the two sections share a longitude. For $A_+$ take
$-\delta,\delta$, respectively, and for $A_-$ their reflections in $x=0$.
For $B_s,C_s$ take $\pi/2,-\pi/2$, respectively. In each case the
difference interval contains zero and lies in
\[
 [-d,d],\qquad d=\arccos\big((-1-2yy')/(rr')\big).
\]
Indeed the common longitude gives $2yy'+rr'\ge-1$, so $d$ is
defined. If $d<\pi$ the interval cannot extend past $\pm d$ since
the product must stay at least $-1$ throughout. This includes
$d=0$, when both sections are singletons.
When $2yy'-rr'=-1$, even the differences $\pm\pi$ are excluded,
since each equality pair in Section~\ref{capup} either has one
level zero and the other of absolute value at most one, or has
levels $1,-1$. In both cases $2yy'-rr'\le-\sqrt3$. Thus for
$d=\pi$ the interval lies in $(-\pi,\pi)$.

The difference of $[a,b]$ and $[a',b']$ is $[a-b',b-a']$.
Both endpoints are affine in $t$, so the inclusion in $[-d,d]$
persists. Equality at $0<t<1$ requires the same extreme difference
at both $t=0$ and $t=1$. For instance, a difference $d$ requires
$b-a'=d$ at both ends of the interpolation.

\subsection{Choosing the two missing vertices}
At $y=0$ let $P_+,Q_+$ be the points of $A_+$ at longitudes
$u_t(0),v_t(0)$ and $P_-,Q_-$ their reflections in $x=0$.
The two points of $A_s$ at $y=\pm1$ are its $R$ vertices.

In $A_s$ a critical pair is either $\{P_s,Q_s\}$ or the pair of
its $R$ vertices. In $B_s$ it must contain a $P$ vertex, and in
$C_s$ a $Q$ vertex. At $t=0,1$ this follows from Section~\ref{capup}
and reflection. For $0<t<1$ the same interval endpoints must
give equality throughout. At level zero the ends of the $B_s$
interval are $P_+,P_-$ and those of the $C_s$ interval are
$Q_+,Q_-$. Thus the test at $t=0$ suffices for $B_s$ and that
at $t=1$ for $C_s$.

As before, take cones to the origin and intersect them with $X$.
We may rotate the cover to match any two missing points at the
angular separation of the chosen vertices. Recall that
$u(0)=\pi/2-\alpha$ and $v(0)=(\theta-\pi)/2$.

\smallskip\noindent\emph{Two upper vertices.}
The separation of $P_+$ and $P_-$ is $\pi-2u_t(0)$. It runs from
$2\alpha$ to $\theta$ as $t$ runs from $0$ to $1$. If both are
missing, transfer the $R$ vertices to the $B$ pieces and then the
$Q$ vertices to the $A$ pieces, as in Section~\ref{capup}.

\smallskip\noindent\emph{One upper and one lower vertex.}
For $0\le t\le1/2$ the separation of $P_+$ and $Q_-$ is
\[
 \pi-u_t(0)-v_t(0)=\pi-(1-2t)(2\theta-\pi).
\]
It runs from $2\pi-2\theta$ to $\pi$. If these two vertices are
missing, then $Q_+$ has no critical partner in $A_+$ and $P_-$
has none in $A_-$. Transfer $Q_+$ to $A_+$ and $P_-$ to $A_-$
whenever they belong to $X$. Even if an $A$ piece still contains
a critical pair of $R$ vertices, neither transfer creates a new
critical pair. Now the $B$ pieces contain no $P$ vertex and the
$C$ pieces contain no $Q$ vertex. They all have diameter less than
$\rad$, so we may transfer the $R$ vertices to the $B$ pieces.
This eliminates the last possible equalities in the $A$ pieces.

In either case we obtain a finite cover by compact sets of diameter
less than $\rad$. This proves the assertion about forbidden angles.

Lemma~\ref{local} gives another proof of the antipodal case.
Take $K=WB$ and apply it to $WX$ for compact extremal $X\subset B$.
Every frame is balanced with $c(R)=0$. For any fixed frame, let
$\eps\downarrow0$ in \eqref{localineq} along a sequence with fixed
sign. By closedness $X$ contains all four vertices of one tetrahedron
of the corresponding cube. Any antipodal pair is a body diagonal
of some such cube, with one endpoint in each tetrahedron.

\subsection{How much surface area is necessary?}\label{area}
For compact extremal $X\subset B$ consider the missing directions
$\Omega=\{u\in\sphere:u/2\notin X\}$. Write $d$ for angular distance
and $p(r)=(1-\cos r)/2$ for the area fraction of a cap of radius $r$.
We show that the area fraction of $\Omega$ is at most $2p(\alpha)-\xi$
for some absolute $\xi>0$.

Declare two directions in $\Omega$ equivalent if their distance is less
than $2\alpha$. Transitivity follows from the first forbidden interval,
since $4\alpha<\theta$. Distances between different classes lie in
$(\theta,2\pi-2\theta)$. There are at most three classes, since four
unit vectors from distinct classes would have pairwise scalar products
below $-1/3$, giving a negative squared norm for their sum. Each class
is open and its closure has diameter at most $2\alpha$. By the spherical
isodiametric inequality~\cite[Theorem~1.2]{BS}, its area fraction is
at most $p(\alpha)$.

\smallskip\noindent\emph{Two classes.}
If the sum of their area fractions could approach $2p(\alpha)$,
each would approach $p(\alpha)$. Pass to Hausdorff limits of their
closures along a common subsequence. By compactness and upper
semicontinuity of area~\cite[Theorem~3.2 and Lemma~3.3]{BS}, each
limit has diameter at most $2\alpha$ and area fraction at least
$p(\alpha)$. Equality in the isodiametric inequality makes both
limits closed caps of radius $\alpha$. All cross distances lie in
$[\theta,2\pi-2\theta]$, an interval of length $2\alpha$.
If $a$ is the distance between the centres, then
$2\alpha<a<\pi-2\alpha$ since no cross pair can coincide or be antipodal.
The great circle through the centres therefore gives all distances in
$[a-2\alpha,a+2\alpha]$, an interval of length $4\alpha$, a contradiction.

\smallskip\noindent\emph{Three classes.}
Label the classes $U_1,U_2,U_3$ and take $c\in U_3$ as the pole.
For $a\in U_1$ and $b\in U_2$,
the triangle inequality through $-c$ gives
\[
 d(a,c)+d(b,c)\le 2\pi-d(a,b)<2\pi-\theta .
\]
Both terms exceed $\theta$. Taking the two suprema independently
shows that the sum of the widths of $U_1$ and $U_2$ in polar angle
is at most $2\pi-3\theta=2\alpha$.

At polar angle $\phi$ occupied by either class, the parallel has
radius $q=\sin\phi\ge\sin(2\pi-2\theta)=4\sqrt2/9>2\sin\alpha$.
Two points in the same class have chord length at most $2\sin\alpha$,
so their circular longitude distance is at most
$2\arcsin(\sin\alpha/q)<\pi/3$. By the arc bound in
Section~\ref{circle} the section lies in an arc of length
\[
 2q\arcsin(\sin\alpha/q)\le \tfrac{2\pi}{3}\sin\alpha,
\]
since $\arcsin x\le(\pi/3)x$ on $[0,1/2]$ by convexity.
Integrating in $\phi$ gives
$\operatorname{area}(U_1)+\operatorname{area}(U_2)\le
4\pi\alpha\sin\alpha/3$. Sum over the three choices of the class
containing the pole. Each area occurs twice, so
\[
 \frac{\operatorname{area}(\Omega)}{4\pi}
 \le \frac{\alpha\sin\alpha}{2}<1-\cos\alpha=2p(\alpha),
\]
where the strict inequality follows from $\tan(\alpha/2)>\alpha/2$.
This proves Corollary~\ref{inball}.

\section{Conclusion and further questions}

By Theorem~\ref{rigid}, every compact extremal set contains
spherical caps. For such sets $X\subset B$, let $\mu_*$ be the
infimum of the fraction of $\Sigma$ covered by $X$. The bound
in Section~\ref{area} and the example $T_\alpha$ give
\[
        1-2p(\alpha)<\mu_*\le1-p(\alpha).
\]
Does removing a single cap of radius $\alpha$ minimize this
fraction? It does if each class of missing directions is an open
cap. Each radius is at most $\alpha$. For two such caps of radii $r,s$ with centres at
distance $a$, the great circle through the centres gives
$\theta\le a-r-s\le a+r+s\le2\pi-2\theta$, so $r+s\le\alpha$.
If the largest radius $r$ is at most $\alpha/2$, the total missing
fraction is at most $3p(\alpha/2)<p(\alpha)$. Otherwise it is at
most $p(r)+2p(\alpha-r)$, a convex function on $[\alpha/2,\alpha]$
with maximum $p(\alpha)$.

For two missing caps of radius $\alpha/2$ in distinct classes,
the centres must be $\pi-\theta/2$ apart. Is the complement in
$\Sigma$ of two such open caps extremal?

Can points off the sphere improve the leading term in
Theorem~\ref{finite}? Let $M_N^\Sigma$ be the maximum over
$F\subset\Sigma$ under the same constraints. Since the net in the
proof lies on $\Sigma$,
\[
 c\le\sqrt N(\rad-M_N)\le\sqrt N(\rad-M_N^\Sigma)\le C .
\]
Do the middle terms have a common limit? In particular, is
$M_N-M_N^\Sigma=o(N^{-1/2})$?

\section*{AI usage}
OpenAI's ChatGPT assisted with the proofs,
arithmetic checks and preparation of the manuscript.

\end{document}